\documentclass[12pt,centertags,oneside]{amsart}
\usepackage{amsmath,amstext,amsthm,amscd,typearea}
\usepackage{amssymb}
\usepackage[mathscr]{eucal}
\usepackage{mathrsfs}
\usepackage{concmath}
\usepackage{charter}
\usepackage{dsfont}
\usepackage{hyperref}
\usepackage{titletoc}
\usepackage{enumitem}
\usepackage{hyperref}
\usepackage{xcolor}
\hypersetup{
    colorlinks=true,
    linkcolor=red!80!black,  
    citecolor=blue, 
    urlcolor=magenta
}

\usepackage[a4paper,width=16.2cm,top=2.8cm,bottom=2.8cm]{geometry}

\numberwithin{equation}{section}

\newcommand{\C}{\mathbb{C}}
\newcommand{\R}{\mathbb{R}}
\newcommand{\N}{\mathbb{N}}
\newcommand{\Q}{\mathbb{Q}}
\newcommand{\PP}{\mathbb{P}}
\newcommand{\cH}{\mathscr{H}}
\newcommand{\sI}{\mathscr{I}}
\newcommand{\cO}{\mathscr{O}}
\newcommand{\cI}{\mathcal{I}}
\newcommand{\cT}{\mathcal{T}}
\newcommand{\Lt}{\widetilde L}

\newcommand{\Xt}{\widetilde X}
\newcommand{\Lh}{\widehat L}
\DeclareMathOperator{\supp}{supp}
\DeclareMathOperator{\Dom}{Dom}
\DeclareMathOperator{\vol}{vol}

\DeclareMathOperator{\pr}{pr}
\newcommand{\ii}{\sqrt{-1}}
\newcommand{\db}{\overline{\partial}}
\newcommand{\ddb}{\partial\overline{\partial}}
\newcommand{\abs}[1]{\lvert #1\rvert}
\newcommand{\norm}[1]{\lVert #1\rVert}
\newcommand{\scal}[2]{\langle #1,#2\rangle}
\newcommand{\sm}{\sigma^{-}}
\newcommand{\sP}{\sigma^{+}}
\newcommand{\Kp}{K'}
\newcommand{\LT}{\Lambda}
\newcommand{\bstar}{\bar\star}
\newtheorem{theorem}{Theorem}[section]
\newtheorem{thmx}{Theorem}

\newtheorem{lemma}[theorem]{Lemma}
\newtheorem{proposition}[theorem]{Proposition}

\newtheorem*{lemma*}{Lemma}
\theoremstyle{definition}
\newtheorem{definition}[theorem]{Definition}

\newtheorem*{definition*}{Definition}

\newtheorem{example}[theorem]{Example}

\begin{document}
\title{Cohomology Dimension Growth for Seminegative Line Bundles on $q$-Concave Manifolds}

\author{Huan Wang}
\address{Institute of Mathematics, Henan Academy of Sciences, Zhengzhou 450046, Henan, China}
\email{huanwang@hnas.ac.cn}
\date{\today}
\begin{abstract}
Let $X$ be a $q$-concave manifold of dimension $n$, and let $(L,h^L)$ and $(E,h^E)$ be holomorphic Hermitian line bundles on $X$. Assume that $L$ is seminegative on a superlevel set of the exhaustion function that contains the exceptional set. We prove that $\dim H^j(X,L^k\otimes E)\le C\,k^{j}$ for $0\le j\le n-q-1$ and all $k\ge1$, and the order $k^j$ cannot be improved in general. It is the $q$-concave counterpart of the corresponding estimate $O(k^{n-j})$ with $j\ge q$ for the cohomology dimension for semipositive line bundles on $q$-convex manifolds. These results can be viewed as an asymptotic version of the Andreotti–Grauert finiteness theorem and a refinement of weak holomorphic Morse inequalities.
\end{abstract}
\maketitle
\setcounter{tocdepth}{1}
\tableofcontents

\section{Introduction}\label{sec:intro}

Let $X$ be a connected complex manifold of dimension $n$, and let $(L,h^L)$ and $(E,h^E)$ be holomorphic Hermitian line bundles on $X$. It is of fundamental importance to study the growth of the dimensions of the cohomology groups $ H^j(X,L^k\otimes E)$ as $k\to\infty$ in complex analytic and algebraic geometry \cite{Dem}\cite{MM}. For instance, if $X$ is compact and $L$ is positive, the cohomology groups vanish for all $j\geq 1$ and sufficiently large $k$. Moreover, $X$ is projective by Kodaira's embedding theorem.
Recall that $(L,h^L)$ is \emph{semipositive} (resp. \emph{seminegative}) at $x\in X$ if its curvature satisfies $\ii R^L\ge0$ (resp. $\ii R^L\le0$) at $x$.

If $X$ is compact and $L$ is semipositive on $X$, then $\dim H^j(X,L^k\otimes E)=o(k^n)$ for $j\ge1$, by Siu's solution of the Grauert--Riemenschneider conjecture \cite{Siu} and Demailly's holomorphic Morse inequalities \cite{Dem85}. Moreover, Berndtsson \cite{Ber} improved this estimate to the optimal order
\begin{equation}\label{eq:Berndtsson}
	\dim H^j(X,L^k\otimes E)=O(k^{n-j}),\qquad j\ge1.
\end{equation}
Its essential part is a local estimate of the Bergman density function of harmonic forms, which was extended to non-compact complex manifolds \cite{W16,W21,W21b} (see Theorem~\ref{thm:berg}). By Serre duality, \eqref{eq:Berndtsson} yields $\dim H^j(X,L^k\otimes E)=O(k^{j})$, $j\le n-1$, for seminegative $L$.

If $X$ is non-compact, a natural setting is due to Andreotti and Grauert \cite{AG}: for every holomorphic vector bundle $F$ on $X$, if $X$ is $q$-convex, $\dim H^j(X,F)<\infty$ for $j\ge q$; if $X$ is $q$-concave, $\dim H^j(X,F)<\infty$ for $0\le j\le n-q-1$  (see Definition \ref{def:concave}). In the $q$-convex case the author has proved the generalization of \eqref{eq:Berndtsson} as follows.

\begin{theorem}[{\cite[Theorem~1.5]{W21}}]\label{thm:W21}
	Let $X$ be a $q$-convex manifold of dimension $n$, $1\le q\le n$, with exhaustion function $\varrho:X\rightarrow [a,b)$, $a\in\R$, $b\in\R\cup\{+\infty\}$ and exceptional set $K$. Assume that there exists $c\in[a,b)$ with
	\[ K\subset\{x\in X:\varrho(x)<c\}\qquad\text{and}\qquad \ii R^L\ge0\ \text{ on } \{x\in X:\varrho(x)<c\} . \]
	Then there exists $C>0$ such that
	\begin{equation}\nonumber
		\dim H^j(X,L^k\otimes E)\le C\,k^{n-j}\qquad\text{for all } j\ge q \text{ and } k\ge 1.
	\end{equation}

\end{theorem}

In the $q$-concave case, by analogy with the compact case,  years ago Marinescu anticipated the order $k^j$ for $0\le j\le n-q-1$ when $L$ is seminegative. For arbitrary $L$, Marinescu \cite{Mar96} and Liu--Marinescu--Wang \cite{LMW} obtained $O(k^n)$ by proving the corresponding holomorphic Morse inequalities. In particular, if $L$ is seminegative on a superlevel set containing the exceptional set, we have proved
\begin{equation}\label{eq:Morse}
	\dim H^j(X,L^k\otimes E)=o(k^n),\qquad 0\le j\le n-q-1.
\end{equation}  

Our main result is the following, which confirms the above expectation.

\begin{thmx}\label{thm:A}
	Let $X$ be a $q$-concave manifold of dimension $n$, $1\le q\le n-1$, with exhaustion function $\varrho:X\to(a,b]$, $a\in\R\cup\{-\infty\}$, $b\in\R$, and exceptional set $K$, and let $(L,h^L)$ and $(E,h^E)$ be holomorphic Hermitian line bundles on $X$. Assume that there exists $c\in(a,b)$ with
	\[ K\subset X_c=\{x\in X:\varrho(x)>c\}\qquad\text{and}\qquad \ii R^L\le0\ \text{ on } X_c . \]
	Then there exists $C>0$ such that
	\begin{equation}\label{eq:A}
		\dim H^j(X,L^k\otimes E)\le C\,k^{j}\qquad\text{for all } 0\le j\le n-q-1 \text{ and } k\ge1 .
	\end{equation}
	In particular, $\dim H^0(X,L^k\otimes E)\leq C$ for all $k\geq 1$.
\end{thmx}

The order $k^j$ in \eqref{eq:A} cannot be improved in general 
(see Example~\ref{ex:optimal}).
Thus Theorem~\ref{thm:A} improves \eqref{eq:Morse} to the optimal order, as \eqref{eq:Berndtsson} improves the bound $o(k^n)$ of Siu and Demailly to the optimal order.

Theorem~\ref{thm:A} extends to $L$ possessing metrics with algebraic singularities, as \cite[Theorem~1.4]{CMW} extends Theorem~\ref{thm:W21}.
Recall that a singular Hermitian metric $h^L$ on $L$ has \emph{algebraic singularities} if $h^L=h^L_0e^{-2\varphi}$, where $h^L_0$ is smooth and, locally,
\[ \varphi=\frac{c}{2}\log\Big(\sum_i\abs{f_i}^2\Big)+\psi , \]
with $c\in\Q_{>0}$, finitely many local generators $f_i$ of a coherent ideal sheaf $\cI\subset\cO_X$, and $\psi$ smooth \cite[Definition~2.1]{CMW}. Let $S(h^L)\subset X$ be the subset on which $h^L$ is not smooth, and let $\sI(h^{L^k})$ denote the Nadel multiplier ideal sheaf of $h^{L^k}$ \cite[Definition~2.2]{CMW}. Outside $S(h^L)$, the form $c_1(L,h^L)$ is smooth and $\sI(h^{L^k})=\cO_X$ for all $k\ge 1$.

\begin{thmx}\label{thm:B}
	Let $X$, $\varrho$, $K$ and $(E,h^E)$ be as in Theorem~\ref{thm:A}, and let $h^L$ be a Hermitian metric with algebraic singularities on a holomorphic line bundle $L$ on $X$. Assume that there exists $c_0\in(a,b)$ with
	\[ K\cup S(h^L)\subset X_{c_0}=\{x\in X: \varrho(x)>c_0\}\qquad\text{and}\qquad \ii R^L\le0\ \text{ on } X_{c_0}\setminus S(h^L). \]
	Then there exists $C>0$ such that
	\begin{equation*}
		\dim H^j\big(X,L^k\otimes E\otimes\sI(h^{L^k})\big)\le C\,k^{j}\qquad\text{for all } 0\le j\le n-q-1 \text{ and } k\ge1 .
	\end{equation*}
\end{thmx}

Theorem~\ref{thm:B} follows from Theorem~\ref{thm:A} by Bonavero's reduction to smooth metrics \cite{Bon} in the form given by \cite[Theorem~2.4]{CMW} for non-compact manifolds. It refines the singular holomorphic Morse inequalities on $q$-concave manifolds \cite[Theorem~3.12]{CMW}\cite[Corollary~4.10]{LMW}, which give the order $o(k^n)$.

The structure of this paper is as follows.
Section~\ref{sec:prelim} collects preliminaries. Section~\ref{sec:geometry} constructs a complete metric $\Theta$ on a superlevel subset of $X$ and a Hermitian metric $h^E_N$ on $E$. Section~\ref{sec:proof} proves Theorem~\ref{thm:A}. The proof combines the fundamental estimate for a complete metric near the concave end with a local estimate of Bergman density functions via the Hodge star operator.  
Section~\ref{sec:singular} proves Theorem~\ref{thm:B}.

\section{Notation and Preliminaries}\label{sec:prelim}

In this section $X$ is a complex manifold of dimension $n$. 
A Hermitian metric $g^{TX}$ on $X$ is identified with its fundamental form $\omega:=g^{TX}(J\cdot,\cdot)$, where $J$ is the complex structure. We then call $(X,\omega)$ a \emph{Hermitian manifold} with volume form $dv_X:=\omega^n/n!$. It is called \emph{complete} if $g^{TX}$ is complete. 

Let $\{w^\alpha\}_{\alpha=1}^n$ be a local orthonormal frame of $T^{(1,0)*}X$ with respect to $\omega$. Then $\omega=\ii\sum_{\alpha=1}^n w^\alpha\wedge\overline w^\alpha$. For increasing multi-indices $I,J$ the forms $w^I\wedge\overline w^J$ give a local orthonormal frame of $\Lambda^{\bullet,\bullet}T^*X$. Denote by $\langle\cdot,\cdot\rangle_\omega$ and $\abs\cdot_\omega$ the Hermitian inner products and norms on $\Lambda^{\bullet,\bullet}T^*X$ induced by $\omega$. Set $K_X:=\Lambda^{n,0}T^*X$.

Let $(F,h^F)$ be a holomorphic Hermitian vector bundle on $X$. Let $p,\ell\in \N$, $0\le p,\ell\le n$. Denote by $\Omega^{p,\ell}(X,F)$ the space of smooth $(p,\ell)$-forms with values in $F$ and $\Omega^{p,\ell}_0(X,F)$ the space of compactly supported smooth $(p,\ell)$-forms with values in $F$.   

Let $(L,h^L)$ be a holomorphic Hermitian line bundle on $X$. If $e_L$ is a holomorphic frame of $L$ on an open subset $U\subset X$, we write $|e_L|^2_{h^L}=e^{-2\phi}$ and call $\phi\in\mathscr C^\infty(U)$ the \emph{local weight} of $h^L$. The curvature of $(L,h^L)$ is $R^L=2\ddb\phi$ locally and the Chern--Weil form is $c_1(L,h^L)=\frac{\ii}{2\pi}R^L$. We write $L^k:=L^{\otimes k}$. The induced metric of $L^k$ is $h^{L^k}:=(h^L)^{\otimes k}$ with local weights $k\phi$, $k\in \N_+$. The dual bundle $L^*$ on $X$ carries the induced dual metric $h^{L^*}$ with weight $-\phi$. Thus $R^{L^*}=-R^L$.

{A real $(1,1)$-form $\gamma$ is \emph{semipositive (resp.  positive)}, denoted by $\gamma\ge0$ (resp.  $\gamma>0$), if and only if
 $\gamma(v,Jv)\ge0$ for all $v\in TX$ (resp.  $\gamma(v,Jv)>0$ for all non-zero $v\in TX$). The definition of seminegative (resp. negative) is analogous.
  $(L,h^L)$ is \emph{semipositive} (resp. \emph{seminegative}) if $\ii R^L\ge0$ (resp. $\ii R^L\le0$).} Locally we can write $\gamma=\ii\sum_{\alpha=1}^n\gamma_\alpha\,w^\alpha\wedge\overline w^\alpha$. The real numbers $\gamma_1\le\dots\le\gamma_n$ are the \emph{eigenvalues of $\gamma$ with respect to $\omega$}. For each $1\le m\le n$, we denote by
\[ \sm_m(\gamma,\omega):=\gamma_1+\dots+\gamma_m,\qquad \sP_m(\gamma,\omega):=\gamma_{n-m+1}+\dots+\gamma_n\qquad \]
the sums of the $m$ smallest, respectively largest, eigenvalues.
Thus $\sm_m(\ii R^L,\omega)\geq 0$ is exactly that $(L,h^L)$ is Nakano $m$-semipositive with respect to $\omega$ (see \cite[Definition~1.1]{W21}).

\subsection{\texorpdfstring{$L^2$}{L2}-Cohomology and the Fundamental Estimate}\label{subsec:L2}

Let $(F,h^F)$ be a holomorphic Hermitian vector bundle on a Hermitian manifold $(X,\omega)$. As in \cite[Sect.~3.1]{MM}\cite[Sect.~2.1]{W21}, we denote by $\scal\cdot\cdot_h=\scal\cdot\cdot_{h,\omega}$ and $\abs\cdot_h=\abs\cdot_{h,\omega}$ the pointwise inner product and norm induced by $\omega$ and $h^F$. We denote by $L^2_{p,\ell}(X,F)$ the space of square integrable $(p,\ell)$-forms with values in $F$, $\db^F=\db^F_{\max}$ the maximal extension of $\db^F$, $\db^{F*}$ its Hilbert space adjoint, and $\vartheta^F$ (or simply $\vartheta$) the formal adjoint of $\db^F$. The Gaffney extension $\square^F=\db^F\db^{F*}+\db^{F*}\db^F$ of the Kodaira Laplacian is self-adjoint. The space of \emph{harmonic $(p,l)$-forms} is
\[ \cH^{p,\ell}(X,F):=\operatorname{Ker}(\square^F)\cap L^2_{p,\ell}(X,F)=\operatorname{Ker}(\db^F)\cap\operatorname{Ker}(\db^{F*})\cap L^2_{p,\ell}(X,F).\] Its elements are smooth, and the (non-reduced) \emph{$L^2$-Dolbeault cohomology} is 
\[ H^{0,\ell}_{(2)}(X,F):=\frac{\operatorname{Ker}(\db^F)\cap L^2_{0,\ell}(X,F)}{\operatorname{Im}(\db^F)\cap L^2_{0,\ell}(X,F)}. \]

\begin{definition}[{\cite[Definition~3.1.7]{MM}}]\label{def:fund}
Let $0\le\ell\le n$. We say the \emph{fundamental estimate} holds in bidegree $(0,\ell)$ for forms with values in $F$, if there exist a compact subset $\Kp\subset X$ and a constant $C_0>0$ such that, for every $s\in\Dom(\db^F)\cap\Dom(\db^{F*})\cap L^2_{0,\ell}(X,F)$,
\begin{equation*}
\norm s^2\le C_0\Big(\norm{\db^Fs}^2+\norm{\db^{F*}s}^2+\int_{\Kp}\abs s_h^2\,dv_X\Big).
\end{equation*}
 The set $\Kp$ is called the \emph{exceptional compact set} of the estimate.
\end{definition}

\begin{theorem}[{\cite[Theorem~3.1.8]{MM}}]\label{thm:hodge}
Assume the fundamental estimate holds in bidegree $(0,\ell)$ for forms with values in $F$, $0\leq \ell\leq n$. Then $\cH^{0,\ell}(X,F)$ is finite dimensional, $\db^F$ has closed range in $L^2_{0,\ell}(X,F)$, and $H^{0,\ell}_{(2)}(X,F)$ is isomorphic to $\cH^{0,\ell}(X,F)$.
\end{theorem}

\begin{lemma}[Andreotti-Vesentini {\cite[Lemma~3.3.1, Corollary~3.3.3]{MM}}]\label{lem:AV}
If $(X,\omega)$ is complete, then $\Omega^{0,\bullet}_0(X,F)$ is dense in $\Dom(\db^F)\cap\Dom(\db^{F*})$ in the graph norm of $\db^F+\db^{F*}$,
and the Hilbert space adjoint $\db^{F*}$ and the maximal extension of $\vartheta^F$ coincide. Consequently, $\cH^{0,\ell}(X,F)$ consists precisely of the smooth forms $s\in L^2_{0,\ell}(X,F)$ with $\db s^F=0$ and $\vartheta^Fs=0$.
\end{lemma}

\subsection{Curvature Operators and Nakano's Inequality}
Let $\gamma$ be a real $(1,1)$-form and let $\LT$ be the adjoint of $\omega\wedge\cdot$. 
Choose a local orthonormal frame $\{w^\alpha\}_{\alpha=1}^n$ with respect to $\omega$ such that $\gamma=\ii\sum_{\alpha=1}^n\gamma_\alpha\,w^\alpha\wedge\overline w^\alpha$. For a form $u=\sum_{I,J}u_{IJ}\,w^I\wedge\overline w^J$ with values in $F$,
\begin{equation}\label{eq:lambda}
\scal{[\gamma,\LT]u}{u}_h=\sum_{I,J}\Big(\sum_{\alpha\in I}\gamma_\alpha+\sum_{\alpha\in J}\gamma_\alpha-\sum_{\alpha=1}^n\gamma_\alpha\Big)\abs{u_{IJ}}_h^2 .
\end{equation}
The coefficient of $\abs{u_{IJ}}^2$ is $\sum_{\alpha\in I\cap J}\gamma_\alpha-\sum_{\alpha\notin I\cup J}\gamma_\alpha$, which is a sum of at most $n$ terms, and $\abs{\gamma_\alpha}\le\abs\gamma_\omega$. Hence
\begin{equation}\label{eq:lambdabound}
\abs{\scal{[\gamma,\LT]u}{u}_h}\le n\,\abs\gamma_\omega\,\abs u_h^2 .
\end{equation}
For $(0,j)$-forms $u$ with values in $F$, $0\leq j\leq n$, \eqref{eq:lambda} becomes
\begin{align}
 \scal{[\gamma,\LT]u}{u}_h=-\sum_{|J|=j}\Big(\sum_{\alpha\notin J}\gamma_\alpha\Big)\abs{u_J}^2\ \ge\ -\sP_{n-j}(\gamma,\omega)\,\abs u_h^2. \label{eq:low}
\end{align}
In particular, if $\ii R^L\le0$, then
\begin{equation}\label{eq:negsign}
\scal{[\ii R^L,\LT]u}{u}_h\ge0.
\end{equation}

The Hermitian torsion of $\omega$ is the operator $\cT_\omega:=[\LT,\partial\omega]$, and it vanishes if and only if $\omega$ is K\"ahler \cite[(1.4.34)]{MM}. 
If $C_\omega:=2\sup_X\abs{\cT_\omega}^2$ is finite, then Nakano's inequality \cite{Dem86}\cite[Theorem~1.4.14]{MM} implies 
\begin{equation}\label{eq:nakano}
\tfrac32\big(\norm{\db^Fs}^2+\norm{\vartheta^Fs}^2\big)\ \ge\ \int_X\scal{[\ii R^F,\LT]s}{s}_h\,dv_X-C_\omega\norm s^2,\qquad s\in\Omega^{\bullet,\bullet}_0(X,F).
\end{equation}

\subsection{Bergman Density Functions and the Berndtsson-Type Estimate}
Let $\{s_i\}_{i\geq 1}$ be an orthonormal basis of $\cH^{0,\ell}(X,F)$. The \emph{Bergman density function} of $\cH^{0,\ell}(X,F)$ is
\begin{equation*}
B_{\cH}(x):=\sum_{i\geq 1}\abs{s_i(x)}^2_{h},\qquad x\in X .
\end{equation*}
Specifically, we denote by $B^\ell_k$ the Bergman density function of $\cH^{0,\ell}(X,L^k\otimes E)$ for holomorphic Hermitian line bundles $(L,h^L)$ and $(E,h^E)$.

\begin{theorem}[{\cite[Theorem~3.1]{W21b}}]\label{thm:berg}
Let $(X,\omega)$ be a Hermitian manifold of dimension $n$ and let $(L,h^L)$ and $(E,h^E)$ be holomorphic Hermitian line bundles on $X$. Let $\Kp\subset X$ be a compact subset and let $U$ be an open neighborhood of $K'$ such that $(L,h^L)$ is semipositive on $U$. Then there exists $C>0$ depending on $\Kp$, $\omega$, $(L,h^L)$ and $(E,h^E)$ such that for all $x\in\Kp$, $k\geq 1$ and $\ell\geq 1$, 
\[ B^\ell_k(x)\le C\,k^{n-\ell}.\]
\end{theorem}

\subsection{Hodge-\texorpdfstring{$\star$}{star} Duality}\label{subsec:hodgestar}
In this subsection $(X,\omega)$ is a Hermitian manifold, and $(F,h^F)$ is a holomorphic Hermitian line bundle on $X$ with the dual bundle $(F^*,h^{F^*})$. 
The wedge product of an $F$-valued form and an $F^*$-valued form is given by the duality pairing $F\times F^*\to\C$.

\begin{definition*}[The conjugate-linear Hodge operator]
Let $0\le p,\ell\le n$.
\begin{enumerate}[label=(\roman*),leftmargin=2em]
\item Let $x\in X$ and $s\in\Lambda^{p,\ell}T^*_xX\otimes F_x$. Then $\bstar_Fs\in\Lambda^{n-p,n-\ell}T^*_xX\otimes F^*_x$ is given by
\[ u\wedge\bstar_Fs=\scal us_h\,dv_X(x)\qquad\text{for all } u\in\Lambda^{p,\ell}T^*_xX\otimes F_x . \tag{H}\label{eq:H} \]
\item For $0\le m\le n$, define
\[ \Psi_F:\Lambda^{0,m}T^*X\otimes(F\otimes K_X)\longrightarrow\Lambda^{n,m}T^*X\otimes F,\qquad \beta\otimes(g\otimes e_\kappa)\longmapsto(\beta\wedge e_\kappa)\otimes g . \]
\item For $0\le j\le n$, the \emph{conjugate-linear Hodge operator} $\bstar$ is given by
\[ \bstar:=\Psi_{F^*}^{-1}\circ\bstar_F:\ \Lambda^{0,j}T^*X\otimes F\longrightarrow\Lambda^{0,n-j}T^*X\otimes(F^*\otimes K_X).\]
\end{enumerate}
\end{definition*}
By \cite[Chapter~VI, (3.2)--(3.6)]{Dem} (where $\bstar_F$ is denoted by $\#$ and defined by \eqref{eq:H}), $\bstar_F$  is conjugate linear, bijective and isometric on each fibre. $\Psi_F$ is an isometric isomorphism on each fibre and commutes with $\db^F$.
Hence $\bstar$ is also conjugate linear, bijective, and isometric on each fibre and smooth. 

By Stokes’ theorem and \eqref{eq:H}, a smooth $(0,j)$-form $s$ satisfies $\db^F s=0$ and $\vartheta^F s=0$ if and only if $\db^F(\bstar s)=0$ and $\vartheta^F(\bstar s)=0$. On a complete manifold, the harmonic spaces consist of the smooth $L^2$ forms annihilated by $\db^F$ and $\vartheta^F$ (Lemma~\ref{lem:AV}). We obtain:

\begin{lemma}[cf.\ {\cite[Theorem~1]{CS}}]\label{lem:star}
Let $(X,\omega)$ be a complete Hermitian manifold of dimension $n$ and let $(F,h^F)$ be a holomorphic Hermitian line bundle. Then, for every $0\le j\le n$, the operator $\bstar$ restricts to a conjugate-linear bijection
\[ \bstar:\cH^{0,j}(X,F)\longrightarrow\cH^{0,n-j}(X,F^*\otimes K_X),\qquad \scal{\bstar s}{\bstar t}_{L^2}=\overline{\scal st}_{L^2} . \]
In particular, the two spaces have the same dimension, and their Bergman density functions coincide.
\end{lemma}

\subsection{\texorpdfstring{$q$}{q}-Convex and \texorpdfstring{$q$}{q}-Concave Manifolds}\label{subsec:AG}

\begin{definition}[{Andreotti--Grauert \cite{AG} \cite[Definition~B.3.2(i)(iii)]{MM}}]\label{def:concave}
Let $X$ be a connected complex manifold of dimension $n$ and let $1\le q\le n$. 

(i) $X$ is \emph{$q$-convex} if it carries a smooth exhaustion function $\varrho:X\to[a,b)$, where $a\in\R$ and $b\in\R\cup\{+\infty\}$, whose \emph{sublevel} sets $\{\varrho<c\}$, $c\in[a,b)$, are relatively compact and whose complex Hessian $\ii\ddb\varrho$ has at least $n-q+1$ positive eigenvalues at every point outside a compact set $K$, the exceptional set.

(ii) $X$ is \emph{$q$-concave} if there exist a smooth function $\varrho:X\to(a,b]$, where $a\in\R\cup\{-\infty\}$ and $b\in\R$, and a compact set $K\subset X$ such that every \emph{superlevel set} $X_c:=\{x\in X:\varrho(x)>c\}$, $c\in(a,b]$, is relatively compact in $X$, and
the complex Hessian $\ii\ddb\varrho$ has at least $n-q+1$ positive eigenvalues at every point of $X\setminus K$.
The function $\varrho$ is the \emph{exhaustion function} and $K$ is the \emph{exceptional set}.
\end{definition}
Here $X_c$ is a superlevel set $\{\varrho>c\}$ of a $q$-concave manifold (in \cite{W21} it is used for the sublevel sets $\{\varrho<c\}$ of a $q$-convex manifold).

\emph{Examples (q-concave).} Let $Z$ be a compact connected complex manifold of dimension $n\ge2$: (1) $Z$ is $q$-concave for every $1\le q\le n-1$, with $\varrho$ constant and $K=Z$; (2) If $A\subset Z$ is a compact complex submanifold of pure codimension $r$, $2\le r\le n$, then $Z\setminus A$ is $(n-r+1)$-concave \cite[p.~35, Example~(2)]{Mar96}; (3) Let $\Omega\subset Z$ be an open set with smooth boundary $b\Omega$ and $\overline\Omega\ne Z$, whose Levi form has at least $n-q$ positive eigenvalues at every point of $b\Omega$, where $1\le q\le n-1$. Then every connected component of $Z\setminus\overline\Omega$ is $q$-concave \cite[Sect.~2.1]{LMW}. For a coordinate ball $\Omega=\{\abs z\le1\}$, see Example~\ref{ex:optimal}.

\begin{theorem}[Andreotti--Grauert \cite{AG}]\label{thm:AG}
Let $X$ be a $q$-concave manifold of dimension $n$. Let $F$ be a holomorphic vector bundle on $X$. Assume that $c$ is a regular value of $\varrho$ with $K\subset X_c$. Then, for all $0\le j\le n-q-1$, $\dim H^j(X,F)<\infty$ and the restriction map $H^j(X,F)\to H^j(X_c,F)$ is injective.
\end{theorem}

\section{Geometry near the Concave Boundary}\label{sec:geometry}
The purpose of this section is to construct a complete metric $\Theta$ and a Hermitian metric $h^E_N$ on $E$
such that the key curvature estimate fulfilled.

Let $X$ be a $q$-concave manifold of dimension $n$. Fix a regular value $c'\in(a,b)$ of $\varrho=\varrho(x)$ such that $K\subset X_{c'}$. Set $r(x):=\varrho(x)-c'\in (a-c',b-c']$. For $\delta>0$ we set
\begin{equation*}
\begin{split}
    &M:=X_{c'}=\{x\in X:r(x)>0\},\\
    &W_\delta:=\{x\in X:\ 0<r(x)<\delta\}.
\end{split}
\end{equation*}
The boundary of $M$ is $bM=\{x\in X: r(x)=0\}$. The set $W_\delta$ is an open one-sided collar of $bM$, with $W_\delta\subset M \Subset X$ for $\delta>0$. Since $K$ is compact and nonempty, $\min_{x\in K}\varrho(x)>c'$. Fix $\delta_0\in(0,\tfrac12]$ such that $2\delta_0<\min_{x\in K}\varrho(x)-c'$ and $d\varrho\neq0$ on the compact subset $\overline{W}_{2\delta_0}=\{x\in X:0\le r(x)\le2\delta_0\}$.
Then $\overline W_{2\delta_0}\cap K=\emptyset$.

\subsection{A Modified Metric}

The form
 $\ii\ddb\varrho$ is Griffiths $q$-positive on $X\setminus K$, and we need to construct a modified metric with respect to which it is Nakano $q$-positive on a given compact subset \cite[Definition~1.1, Remark~2.4]{W21}.
Here $\omega_0$ is an arbitrary Hermitian metric on $X$.

\begin{lemma}\label{lem:adapted} 
Let $W\subset X\setminus K$ be compact and let $U\subset X$ be open with  $W\subset U$. Let $C_1>0$. There exists a Hermitian metric $\omega$ on $X$ such that $\omega=\omega_0$ on $X\setminus U$ and the eigenvalues $\lambda_1\le\dots\le\lambda_n$ of $\ii\ddb\varrho$ with respect to $\omega$ satisfy for $q\le m\le n$,
\[ \lambda_1+\dots+\lambda_m\ \ge\ C_1\qquad\text{on $W$}. \]
\end{lemma}

\begin{proof}
We may assume $W\neq\emptyset$. Let $A$ be the endomorphism of $T^{(1,0)}X$ defined by $\ii\ddb\varrho(u,\bar v)=\omega_0(Au,\bar v)$. It is self-adjoint with respect to $\omega_0$. Its eigenvalues $\tau_1\le\dots\le\tau_n$ are continuous and $\varepsilon:=\min_W\tau_q>0$. For $s>0$, $g_s(u,\bar	v):=\omega_0(e^{-sA}u,\bar v)$ is a smooth Hermitian metric, and $\ii\ddb\varrho$ has the eigenvalues $\tau_ie^{s\tau_i}$ with respect to $g_s$. Since $ye^{sy}\ge-1/es$ for $y\in\R$, $ye^{sy}$ is increasing for $y\ge0$, and any $q$ indices contain some $i\ge q$, we get on $W$, for $q\le m\le n$ ans sufficiently large $s$,
\[ \lambda_1+\dots+\lambda_m\ \ge\ \lambda_1+\dots+\lambda_q\ \ge\ \varepsilon e^{s\varepsilon}-(q-1)/(es)\ \ge C_1. \]
Set $\omega:=\chi g_s+(1-\chi)\,\omega_0$, with $\chi\in\mathscr C^\infty_0(U,[0,1])$ equal to $1$ near $W$.
\end{proof}

From now on we denote by $\omega$ the metric of Lemma~\ref{lem:adapted} for $W=\overline W_{2\delta_0}\subset U$.

For $y\in\overline W_{2\delta_0}$, let $\mathcal{L}_y$ be the restriction of $\ii\ddb\varrho$ to the complex tangent space $T^{(1,0)}_y\{\varrho=\varrho(y)\}=T^{(1,0)}_y X\cap\ker(\partial\varrho)$ and let $\mu_1\le\dots\le\mu_{n-1}$ be its eigenvalues with respect to $\omega$. The Cauchy interlacing theorem for the restriction of a Hermitian form to a hyperplane gives $\mu_i\ge\lambda_i$ for $1\le i\le n-1$. Hence, by Lemma~\ref{lem:adapted}, we have
\begin{equation}\label{eq:H'}
\sm_m(\mathcal{L}_x,\omega) \ge C_1\qquad\text{for}\quad x\in\overline W_{2\delta_0}\ \text{ and } q\le m\le n-1 .
\end{equation}

Fix a constant $A_r\ge1$ such that $A_r^{-1}\le\abs{\partial r}_\omega\le A_r$ on $\overline W_{2\delta_0}$. 

\subsection{A Complete Metric of Bergman Type}
Fix $\kappa\in \mathscr C^\infty(\R,[0,1])$ with $\kappa=1$ on $(-\infty,\delta_0]$ and $\kappa=0$ on $[2\delta_0,\infty)$.  We define a Hermitian metric on $M$ as follows.
\begin{equation*}
\Theta:=\omega+\kappa(r)\Big(\frac{\omega}{r}+\frac{\ii\,\partial r\wedge\db r}{r^2}\Big).
\end{equation*}

	\begin{lemma}\label{lem:omt}\leavevmode
    The metric $\Theta$ satisfies the following properties: 
\begin{enumerate}[label=(\alph*),leftmargin=2em]
\item The metric $\Theta$ is complete on $M$ and equals $\omega$ on $M\setminus W_{2\delta_0}$.
\item The norm $\abs{\partial\Theta}_{\Theta}$ is bounded and the torsion $\cT_{\Theta}=[\Lambda_\Theta,\partial\Theta]$ is bounded on $M$.
\item The metric $\Theta\ge\omega$ on $M$ and
the volume $dv_M\le C\,r^{-n-1}dv_X$ on $W_{\delta_0}$.
\end{enumerate}
\end{lemma}

\begin{proof}
On $W_{\delta_0}$, we have $\kappa(r)=1$.
 We choose a local orthonormal frame $\{w^\alpha\}_{\alpha=1}^n$ of $T^{(1,0)*}X$ with respect to $\omega$ such that $w^1=\partial r/\abs{\partial r}_\omega$. Therefore, we obtain $\ii\partial r\wedge\db r=\abs{\partial r}^2_\omega\,\ii w^1\wedge\overline w^1$ and
\[ \Theta|_{W_{\delta_0}}=\ii\Big(1+\frac1r+\frac{\abs{\partial r}_\omega^2}{r^2}\Big)\,w^1\wedge\overline w^1+\ii\Big(1+\frac1r\Big)\sum^n_{\alpha\ge2}w^\alpha\wedge\overline w^\alpha. \]
We define a local orthonormal frame $\{\theta^\alpha\}_{\alpha=1}^n$ with respect to $\Theta$ by $\theta^\alpha:=s_\alpha^{-1}w^\alpha$, where
\begin{equation}\label{eq:scales}
s_1:=\frac{r}{(r^2+r+\abs{\partial r}_\omega^2)^{1/2}}\le A_r\,r,\qquad s_\alpha:=\Big(\frac{r}{1+r}\Big)^{1/2}\le r^{1/2},\quad\alpha\ge2.
\end{equation}
Since $r<\delta_0\le\frac12$ and $A_r\ge1$, we have for all $\alpha$,
\begin{equation}\label{eq3.5a}
    s_\alpha\le A_r\,r^{1/2}
\end{equation}
Moreover, $\partial r=\abs{\partial r}_\omega\,s_1\theta^1$, so 
\begin{equation}\label{eq*1}
    \abs{\partial r}_{\Theta}=\abs{\partial r}_\omega\,s_1\le r.
\end{equation}
Since $w^I\wedge\overline w^J=s_Is_J\,\theta^I\wedge\overline\theta^J$ with $s_I:=\prod_{i\in I}s_i$, 
 we have $\abs{w^I\wedge\overline w^J}_{\Theta}\le A_r^p\,r^{p/2}$ by \eqref{eq3.5a}. 
 
 For any smooth $p$-form $\xi$ on a neighbourhood of $\overline W_{\delta_0}$, $p\geq 1$, we define 
 \begin{equation*}
      C_\xi:=A_r^p\,\max\{ \abs\xi_\omega(x):x\in {\overline W_{\delta_0}}\}.
 \end{equation*}
We have
\begin{equation}\label{eq:pform}
\abs\xi_{\Theta}\le C_\xi\,r^{p/2}\quad \mbox{on}\quad W_{\delta_0}.
\end{equation}
	
For (a), the proof is as follows. Since $\kappa(r)=0$ for $r\ge2\delta_0$, it is clear that $\Theta=\omega$ there. From $\ii\partial r\wedge\db r\geq 0$, we have $\Theta$ is a Hermitian metric on $M$ with $\Theta\ge\omega$. Let $g^{\Theta}(u,v)=\Theta(u,Jv)$ be the corresponding Riemannian metric.

For a real tangent vector $v\in TM$, we have $(\ii\partial r\wedge\db r)(v,Jv)=2\abs{\partial r(v)}^2$.
Moreover, from $\Theta\ge r^{-2}\,\ii\partial r\wedge\db r$ on $W_{\delta_0}$ and $dr(v)=2\,\mathrm{Re}\,\partial r(v)$, it follows that 
\begin{equation}\label{eq:dlogr}
\abs{d(\log r)(v)}\le\sqrt2\,\abs v_{g^{\Theta}},\qquad v\in T_xM,\ x\in W_{\delta_0}.
\end{equation}
{Let $x\in M$, and set $\rho_0:=\min\{r(x),\delta_0\}$. Let $y\in M$ with $r(y)<\rho_0$. Let $\gamma:[0,1]\to M$ be a piecewise $\mathscr C^1$ curve from $x$ to $y$. Then $t_0:=\max\{t\in[0,1]:r(\gamma(t))\ge\rho_0\}$
exists. Moreover, $t_0<1$, $r(\gamma(t_0))=\rho_0$, and $\gamma(t)\in\{r<\rho_0\}\subset W_{\delta_0}$ for $t_0<t\le1$. Since
\[ d(\log r)(\gamma'(t))=\frac{d}{dt}\log r(\gamma(t)), \]
and integrating \eqref{eq:dlogr} along $\gamma|_{[s,1]}$ and letting $s\downarrow t_0$, we obtain
$$\log(\rho_0/r(y))\le\sqrt2 \inf_\gamma \,L_{\Theta}(\gamma)= \sqrt2 d_{\Theta}(x,y),$$ where $L_{\Theta}$ denotes the length and $d_{\Theta}$ denotes the geodesic distance with respect to $\Theta$. 
Thus, the $d_{\Theta}$-ball of radius $R$ centred at $x$ lies in $\{r\ge\rho_0e^{-\sqrt2R}\}$, which is compact. Hence closed bounded subsets of $M$ are compact, and $(M,\Theta)$ is complete by the Hopf--Rinow theorem.}

To prove (b),  since $\Theta$ is smooth on the compact $\{r\ge\delta_0\}$, $\abs{\partial\Theta}_{\Theta}$ is bounded. On $W_{\delta_0}$, 
\begin{equation}\label{eq:dTt}
\partial\Theta=\Big(1+\frac1r\Big)\partial\omega-\frac{1}{r^2}\,\partial r\wedge\omega-\frac{\ii}{r^2}\,\partial r\wedge\ddb r .
\end{equation}
By \eqref{eq:pform}, $\abs{\partial\omega}_{\Theta}\le Cr^{3/2}$, $\abs{\omega}_{\Theta}\le Cr$ and $\abs{\ddb r}_{\Theta}\le Cr$. Using \eqref{eq*1} and $\abs{\xi\wedge\eta}_{\Theta}\le C_n\abs\xi_{\Theta}\abs\eta_{\Theta}$ and $r\le 1$, we see that the norm of each term on the right side of \eqref{eq:dTt} with respect to $\Theta$ is bounded. Thus, $\abs{\partial\Theta}_{\Theta}$ is bounded on $W_{\delta_0}$. By $\abs{\cT_{\Theta}}\le C_n\abs{\partial\Theta}_{\Theta}$, we have
$C_{\Theta}:=2\sup_M\abs{\cT_{\Theta}}^2$ is finite as in \eqref{eq:nakano}.

For (c), by definition, we have $\Theta-\omega\ge0$.
We write $\Theta=\sqrt{-1}\sum_{\alpha=1}^n s_\alpha^{-2}w^\alpha\wedge\overline{w}^\alpha$ on $W_{\delta_0}$. By \eqref{eq:scales}, $r<\frac12$ and $\abs{\partial r}_\omega\le A_r$, we have 
\[ \frac{dv_M}{dv_X}=\frac{\Theta^n}{\omega^n}=\prod_{\alpha=1}^ns_\alpha^{-2}\le C\,r^{-n-1}. 
\]
The proof is complete.
\end{proof}

\subsection{A Modified Metric on \texorpdfstring{$E$}{E} and the Key Curvature Estimate}
For $N\ge1$, define a Hermitian metric on the line bundle $E$ over $M$ by
\begin{equation}\label{eq:weight}
h^E_N:=h^E\exp\big(N\kappa(r)\log r\big),\qquad E_N:=(E,h^E_N) \quad\text{on }E|_M.
\end{equation}
If $\phi^E$ is a local weight of $h^E$, then $\phi^E-\frac N2\log r$ is a local weight of $h^E_N$ on $W_{\delta_0}$, so we have
\begin{equation}\label{eq:curvweight}
\ii R^{E_N}
=\ii R^E+N\Big(-\frac{\ii\ddb r}{r}+\frac{\ii\,\partial r\wedge\db r}{r^2}\Big).
\end{equation}

\begin{lemma}[Key curvature estimate]\label{lem:key}
There exist $\delta_1\in(0,\delta_0]$ and $C_2>0$, such that for every holomorphic Hermitian vector bundle $(F,h^F)$, $N\ge1$, $0\le j\le n-q-1$, and $u\in\Omega^{0,j}(W_{\delta_1},F)$, we have
\begin{equation}\label{eq-kce}
    \scal{[\ii R^{E_N},\Lambda_\Theta]u}{u}_h\ \ge\ (N-C_2)\,\abs u^2_{\Theta},
\end{equation}
where the pointwise inner product and norm are induced by $\Theta$ and $h^F$.
\end{lemma}

\begin{proof}
For any $x\in W_{\delta_0}$, $0<r:=r(x)<\delta_0\le\frac12$. 
	Let $w^\alpha$, $\theta^\alpha$ and $s_\alpha$ be as in the proof of Lemma~\ref{lem:omt}.
    We have $\{w_j\}_{j=2}^n$ is a local orthonormal frame of $T^{1,0}X\cap\ker(\partial\varrho)$ near $x$.
\begin{equation}\label{eq-lv}
\begin{split}
     \ii\ddb\varrho=\ii\sum_{\alpha,\beta=1}^n H_{\alpha\beta}\,w^\alpha\wedge\overline w^\beta,\quad
      \mathcal{L}=\ii\sum_{\alpha,\beta\geq 2}^n H_{\alpha\beta}\,w^\alpha\wedge\overline w^\beta ,
\end{split}
\end{equation}
Set $C_H:=\max\{\abs{\ii\ddb\varrho}_\omega(x):x\in\overline W_{\delta_0}\}$.
It is clear that $\abs{H_{\alpha\beta}}\le C_H$ on $W_{\delta_0}$. 

We write 
\begin{equation*}
	\begin{split}
		\ii\ddb(-\log r)=-\frac{\ii\ddb r}{r}+\frac{\ii\,\partial r\wedge\db r}{r^2}
		=\sqrt{-1}\sum_{\alpha,\beta=1}^n b_{\alpha\beta}\theta^\alpha\wedge \overline{\theta}^\beta. 
	\end{split}
\end{equation*}
Here, by \eqref{eq:scales}, we have
 \begin{equation*}
     b_{\alpha\beta}=-\frac{s_\alpha s_\beta}{r}\,H_{\alpha\beta}+\delta_{\alpha1}\delta_{\beta1}\,\frac{\abs{\partial r}^2_\omega\,s_1^2}{r^2}.
 \end{equation*}

Next we write $\ii\ddb(-\log r)$ into two parts $\gamma_0$ and $R_1$ as follows. We will show that $\gamma_0$ provides the constant $N>0$ in \eqref{eq-kce} and $R_1$ is bounded by a constant.
\begin{equation}\label{eq:gamma0}
\ii\ddb(-\log r)=\gamma_0+R_1,
\end{equation}
where
\begin{equation}
	\begin{split}\label{eq-ev-gamma0}
		&\gamma_0:=\ii\theta^1\wedge\overline\theta^1-\ii\sum_{\alpha,\beta\ge2}H_{\alpha\beta}\,\theta^\alpha\wedge\overline\theta^\beta,\\
		&R_1:=\sqrt{-1}\sum_{\alpha,\beta=1}^n  (R_1)_{\alpha\beta}\theta^\alpha\wedge\overline{\theta}^\beta .
	\end{split}
\end{equation}

From \eqref{eq:scales}, if $\alpha,\beta\ge2$, $(R_1)_{\alpha\beta}=H_{\alpha\beta}\,r/(1+r)$ and $|(R_1)_{\alpha\beta}|\leq C_Hr$; if exactly one of $\alpha,\beta$ equals $1$, $(R_1)_{\alpha\beta}=-H_{\alpha\beta}s_\alpha s_\beta/r$ and $|(R_1)_{\alpha\beta}|\leq C_HA_rr^{1/2}$. Moreover, 
\begin{equation*}
	\begin{split}
		&(R_1)_{11}=-\frac{s_1^2}{r}\,H_{11}-\frac{r^2+r}{r^2+r+\abs{\partial r}^2_\omega},\\ &\abs{(R_1)_{11}}\le C_HA_r^2\,r+A_r^2(r^2+r)\le(C_H+2)A_r^2\,r,
	\end{split}
\end{equation*}
by \eqref{eq:scales}.
Since $r\le r^{1/2}$ and $A_r\ge1$ below \eqref{eq:H'}, we set $C_R:=(n^2C_H+2)A_r^2$. Then
\begin{equation}\label{eq-r1}
    \abs{R_1}_{\Theta}\le\sum_{\alpha,\beta}\abs{(R_1)_{\alpha\beta}}\le C_R\,r^{1/2}.
\end{equation}

 Let $\mu_1\le\dots\le\mu_{n-1}$ be the eigenvalues of $\mathcal{L}_x$ with respect to $\omega$.
 From \eqref{eq-lv} and \eqref{eq-ev-gamma0}, 
 the eigenvalues of $\gamma_0$ with respect to $\Theta$ are $1$ and $-\mu_1$,$\dots$, $-\mu_{n-1}$.  Let $0\le j\le n-q-1$ and $m:=n-j$. The sum of $m$ of these eigenvalues of $\gamma_0$ either contains the eigenvalue $1$ and $m-1$ of the numbers $-\mu_i$, and is at most $1-\sm_{m-1}(\mathcal{L}_x,\omega)$; or it consists of $m$ of the numbers $-\mu_i$, and is then at most $-\sm_m(\mathcal{L}_x,\omega)$. 
Hence, by \eqref{eq:H'} for $C_1=3$, $\sP_{m}(\gamma_0,\Theta)\le-2$ with respect to $\Theta$. For every $u\in\Lambda^{0,j}T^*_xX\otimes F_x$, by \eqref{eq:low}, we have
\begin{equation}\label{eq-gamma0}
    \scal{[\gamma_0,\Lambda_\Theta]u}{u}_h\ \ge\ -\sP_{n-j}(\gamma_0,\Theta)\,\abs u^2_{\Theta}\ \ge\ 2\abs u^2_{\Theta}.
\end{equation}

By \eqref{eq:pform} for $p=2$, $\abs{\ii R^E}_{\Theta}\le C_E\,r$. 
By \eqref{eq:curvweight} and \eqref{eq:gamma0}, we  have
\[ \ii R^{E_N}=N\gamma_0+NR_1+\ii R^E \]
on $W_{\delta_0}$. From \eqref{eq:lambdabound},\eqref{eq-r1} and \eqref{eq-gamma0}, we have
\[ \begin{aligned} 
\scal{[\ii R^{E_N},\Lambda_\Theta]u}{u}_h\ &\ge\ 2N\abs u^2_{\Theta}-n\big(N\abs{R_1}_{\Theta}+\abs{\ii R^E}_{\Theta}\big)\abs u^2_{\Theta}\\ &\ge\ \big(2N-nNC_Rr^{1/2}-nC_Er\big)\abs u^2_{\Theta} . \end{aligned} \]
 The assertion follows by choosing $\delta_1:=\min\{\delta_0,(nC_R)^{-2}\}$ and $C_2:=nC_E$.
\end{proof}

\section{Proof of Theorem~\ref{thm:A}}\label{sec:proof}

In this section, we use $\omega$, $\Theta$, $\delta_0$, $\delta_1$, $C_2$ and $h^E_N$ given in Sect.~\ref{sec:geometry}.
Here the $L^2$-norms, adjoints and harmonic spaces on $M$ are with respect to the complete metric $\Theta$ and $h^{L}$ and $h^E_N$.
  We still write $\db^E_k$ for the maximal extension of $\db^{L^k\otimes E}$ on $L^2_{0,\bullet}(M,L^k\otimes E_N)$, $\db^{E*}_k$ for its Hilbert space adjoint, and $\vartheta^E_k$ for its formal adjoint. 

\subsection{The Fundamental Estimate}

\begin{proposition}[Fundamental estimate]\label{prop:fund}
Let $\ii R^L\le0$ on $W_{\delta_0}$. Set $N_0:=1+C_2+C_{\Theta}$ and $\Kp:=\{x\in M:r(x)\ge\delta_1/2\}$. Then there exists $C_0>0$ such that for $N\ge N_0$, $k\ge1$, and $s\in\Dom(\db^E_k)\cap\Dom(\db^{E*}_k)\cap L^2_{0,j}(M,L^k\otimes E_N)$ with $0\le j\le n-q-1$, 
we have
\[ \norm s^2\ \le\ C_0\Big(\norm{\db^E_ks}^2+\norm{\db^{E*}_ks}^2+\int_{\Kp}\abs s^2dv_M\Big). \]
\end{proposition}
\begin{proof}
Let $0\leq j\leq n-q-1$. Let $s\in\Omega^{0,j}_0(M,L^k\otimes E)$ with $\supp s\subset W_{\delta_1}$. 
By \eqref{eq:negsign}, $\scal{[\ii R^L,\Lambda_\Theta]s}{s}_h\ge0$. By Lemma~\ref{lem:key} we have on $W_{\delta_1}$, for $N\geq 1$,
\[ \scal{[\ii R^{E_N},\Lambda_\Theta]s}{s}_h\ge(N-C_2)\abs s^2_{\Theta}. \]
 Thus, from Lemma~\ref{lem:omt} (b) and \eqref{eq:nakano} on $(M,\Theta)$, it follows that for $N\ge N_0$,
\[ \tfrac32\big(\norm{\db s}^2+\norm{\vartheta s}^2\big)\ 
\ge\ \norm s^2. \]

Let $\eta=\eta(r)$ be a smooth function on $M$ with values in $[0,1]$, $\eta=1$ where $r\le\delta_1/2$ and $\eta=0$ where $r\ge3\delta_1/4$. Then $\supp(1-\eta)$ and $\supp (d\eta)$ lie in $\Kp$. Moreover, $\abs{\db\eta}_{\Theta}\le\sup\abs{\eta'}\cdot\abs{\db r}_{\Theta}\le C_\eta$, because $\abs{\db r}_{\Theta}=\abs{\partial r}_{\Theta}\le r$ on $W_{\delta_0}$ from \eqref{eq*1}. 

Now let $s\in\Omega^{0,j}_0(M,L^k\otimes E)$. Then $\eta s$ is smooth with compact support in $W_{\delta_1}$, and
\[ \db^E_k(\eta s)=\eta\,\db^E_k s+\db\eta\wedge s,\qquad\vartheta^E_k(\eta s)=\eta\,\vartheta^E_k s-(\db\eta\wedge\cdot)^*s , \]
where $(\db\eta\wedge\cdot)^*$ is the pointwise adjoint of $\db\eta\wedge\cdot$, with the norm at most $\abs{\db\eta}_{\Theta}$. 
Thus
\[ \norm{\eta s}^2\le3\big(\norm{\db^E_k s}^2+\norm{\vartheta^E_k s}^2\big)+6C_\eta^2\int_{\Kp}\abs s^2 , \]
and hence
\[ \norm s^2\le2\norm{\eta s}^2+2\norm{(1-\eta)s}^2\le6\big(\norm{\db^E_k s}^2+\norm{\vartheta^E_k s}^2\big)+(12C_\eta^2+2)\int_{\Kp}\abs s^2 . \]
Since $(M,\Theta)$ is complete, by Lemma~\ref{lem:AV}, the conclusion holds with  $C_0:=12C_\eta^2+6$.
\end{proof}

\subsection{Restriction to \texorpdfstring{$M$}{M}}
For $k\ge1$ and $N\ge1$, $L^k\otimes E$ carries the smooth Hermitian metrics $h_k:=h^{L^k}\otimes h^E$ on $X$ and $h_{k,N}:=h^{L^k}\otimes h^E_N$ on $M$. 
Note that $h_{k,N}=r^Nh_k$ on $W_{\delta_0}$ by \eqref{eq:weight}. 
By the definition of the maximal extension (Sect.~\ref{subsec:L2}), for $0\le\ell\le n-1$, $s_1\in L^2_{0,\ell}(M,L^k\otimes E_N)$ and $s_2\in L^2_{0,\ell+1}(M,L^k\otimes E_N)$ we have $s_1\in\Dom(\db^E_k)$ and $\db^E_ks_1=s_2$ if and only if, for all $\phi\in\Omega^{0,\ell+1}_0(M,L^k\otimes E)$,
\begin{equation}\label{eq:weak}
\langle s_1, {\vartheta^E_k\phi}\rangle_{L^2}=\langle s_2,\phi\rangle_{L^2}.
\end{equation}

\begin{proposition}[Injection into $L^2$-cohomology]\label{prop:inj}
Let $N>n$ and $0\le j\le n-q-1$. For every $k\ge1$, restriction of smooth forms from $X$ to $M$ induces an injective linear map
\[ H^j(X,L^k\otimes E)\ \hookrightarrow\ H^{0,j}_{(2)}(M,L^k\otimes E_N) . \]
\end{proposition}

\begin{proof}Fix $k\ge 1$. We show that $\iota_j:H^{0,j}(X,L^k\otimes E)\to H^{0,j}_{(2)}(M,L^k\otimes E_N)$, $[s]\mapsto[s|_M]$, is well defined. Let $s\in\Omega^{0,\ell}(X,L^k\otimes E)$. By Lemma~\ref{lem:omt}(c),  we have on $W_{\delta_0}$,
\[ \abs s^2_{h_{k,N},\Theta}\,dv_M\le C_{s,k}\,r^{N-n-1}\,dv_X . \]
Since $dr\ne0$ on  $\overline W_{\delta_0}$, $r$ can be viewed as a local coordinate, and $\int_{W_{\delta_0}}r^\sigma dv_X$ is finite for $\sigma>-1$. Therefore, for $N>n$, we get $s|_M\in L^2_{0,\ell}(M,L^k\otimes E_N)$. Applying this to $s$ and $\db^E_k s$, \eqref{eq:weak} implies $s|_M\in\Dom(\db^E_k)$ and $\db^E_k(s|_M)=(\db^E_k s)|_M$. 
	
Let $s\in\Omega^{0,j}(X,L^k\otimes E)$ with $\db^E_k s=0$ and $\iota_j[s]=0$. We show that  $[s]=0$ in $H^{0,j}(X,F)$. If $j=0$, then $s|_M=0$. If $j\ge1$, then $s|_M=\db^E_k f$ for some $f\in\Dom(\db^E_k)$ with $f\perp\operatorname{Ker}(\db^E_k)$. For $\psi\in\Omega^{0,j-1}_0(M,L^k\otimes E)$ we have $\scal f{\db^E_k\vartheta^E_k\psi}_{L^2}=0$, and $\scal f{\vartheta^E_k\db^E_k\psi}_{L^2}=\scal{\vartheta^E_k(s|_M)}\psi_{L^2}$. Thus $f$ is a weak solution of $\square^E_k f=\vartheta^E_k(s|_M)$, so $f$ is smooth and $\db^E_k f=s|_M$, that is, $[s|_M]=0$ in $H^{0,j}(M,F)$. Finally, the assertion follows from Theorem~\ref{thm:AG}.
\end{proof}

\subsection{Proof of Theorem~\ref{thm:A}}\label{subsec:proofA}
By Sard's theorem we choose a regular value $c'$ of $\varrho$ with $c<c'<\min_K\varrho$; then $K\subset M:=X_{c'}\subset X_c$ and $\ii R^L\le0$ on $M$. 
We fix $N:=\max(N_0+1,n+1)$. Let $0\le j\le n-q-1$ and $k\ge1$. By Theorem~\ref{thm:hodge}, Proposition~\ref{prop:fund} and Proposition~\ref{prop:inj}, we have
\[
\dim H^j(X,L^k\otimes E)\le\dim\cH^{0,j}(M,L^k\otimes E_N).
\]

Let $B^j_k$ be the Bergman density function of $\cH^{0,j}(M,L^k\otimes E_N)$ and let $\hat{B}^{n-j}_k$ be the Bergman density function of $\cH^{0,n-j}\big(M,(L^*)^k\otimes E_N^*\otimes K_M\big)$. By Theorem~\ref{thm:berg} and Lemma~\ref{lem:star} on $(M,\Theta)$ with $\Kp\subset \{r>\delta_1/4\}$, there exists $C>0$ such that \[ B^j_k=\hat{B}^{n-j}_k\le C\,k^{j}\qquad\text{on }\Kp,\ k\ge1 . \]

From Proposition~\ref{prop:fund}, we have $\norm s^2\le C_0\int_{\Kp}\abs s^2dv_M$ for $s\in\cH^{0,j}(M,L^k\otimes E_N)$. For an orthonormal basis $\{s_i\}_{i\geq 1}$, it follows that 
\begin{equation}\label{eq-fin}
    \dim\cH^{0,j}(M,L^k\otimes E_N)=\sum_{i\geq 1}\norm{s_i}^2\le C_0\int_{\Kp}B^j_k\,dv_M\le C_0\,C\vol_M(\Kp)\,k^j .
\end{equation}
Taking the maximum of the constants in \eqref{eq-fin} over $0\le j\le n-q-1$ leads to \eqref{eq:A}. \qed

\subsection{Optimality}
To show that the order $k^j$ cannot be improved in general, we study $q$-concave manifolds by removing a closed ball from a compact manifold. We introduce the following fact which will be used in Example \ref{ex:optimal}. 

\begin{proposition}
\label{lem:restr}
Let $Z$ be a connected compact complex manifold of dimension $n\ge2$. Let $z:U\to\C^n$ be a holomorphic chart with $z(U)\supset\{z\in\C^n:\abs z\le2\}$, and let $\Delta:=\{z\in \C^n:\abs z\le1\}$. Then for every holomorphic vector bundle $F$ on $Z$ the restriction map
$H^j(Z,F)\to H^j(Z\setminus\Delta,F)$
is injective for $0\le j\le n-1$.
\end{proposition}
\begin{proof}
For $j=0$ this is the identity theorem. For $1\le j\le n-1$, let $s$ be a smooth $\db$-closed $(0,j)$-form on $Z$ with values in $F$, such that $s=\db^F v$ on $Z\setminus\Delta$ for a smooth form $v$. Choose $\chi\in \mathscr C^\infty(Z,[0,1])$ with $\chi=0$ near $\Delta$ and $\chi=1$ outside $\{z\in\C^n:\abs z\le5/4\}$. Then $\tilde s:=s-\db(\chi v)$ is $\db^F$-closed with support in $\{z\in\C^n:\abs z\le5/4\}$ such that $[\tilde s]=[s]$. Set $V:=\{z\in\C^n:\abs z<3/2\}$, which is Stein. Let $\xi$ be a smooth $\db^{F^*}$-closed $(n,n-j)$-form on $Z$ with values in $F^*$. Since $n-j\ge1$, we have $\xi=\db^{F^*}\zeta$ on $V$ for some $\zeta\in\Omega^{n,n-j-1}(V,F^*)$. By Stokes' theorem,
\[ \int_Z \tilde s\wedge\xi=\int_V \tilde s\wedge\db^{F^*}\zeta=0 . \]
Therefore, $[s]=[\tilde s]=0$ by Serre duality.
\end{proof}

\begin{example}\label{ex:optimal}
{Let $0\le j\le n-2$ and let $Y$ be a connected compact complex manifold of dimension $n-j$. Put $Z=\PP^j\times Y$ ($Z=Y$ for $j=0$). Let $z:U\to\C^n$ and $\Delta=\{\abs z\le1\}$ be as in Proposition \ref{lem:restr}. Set $X:=Z\setminus\Delta$.} 

Let $\chi\in \mathscr C^\infty(\R)$ be nondecreasing with $\chi(t)=t$ for $t\le2$ and $\chi(t)=3$ for $t\ge4$. Set
\[ \varrho:=\chi(\abs z^2)\ \text{ on } U\setminus\Delta,\qquad \varrho:=3\ \text{ on } X\setminus U. \]
Since $\varrho=3$ on $\{|z|\geq 2\}$, it follows that $\varrho:X\to(1,3]$ is smooth. 
For $c\in(1,3]$ the closure of $X_c$ is contained in $Z\setminus \{|z|^2<\min(c,2)\}$, so it is a compact subset of $X$. {The form $\ii\ddb\varrho=\ii\ddb\abs z^2>0$ on $\{1<\abs z^2<2\}$. Hence $X$ is $q$-concave for all $1\le q\le n-1$ with the exhaustion function $\varrho$ and the exceptional set $K:=X\setminus\{\abs z^2<2\}$. Every $c\in(1,2)$ is a regular value of $\varrho$ with $K\subset X_c$.

Let $\omega_{FS}$ be the Fubini--Study form on $\PP^j$ and $h_{FS}$ the corresponding metric on $\cO(1)$, with $\omega_{FS}=c_1(\cO(1),h_{FS})$. Let $\pr_1:Z\to\PP^j$ and $\pr_2:Z\to Y$ be the projections, and let $L:=\pr_1^*\cO(-1)$ with the metric $\pr_1^*h_{FS}^*$; then $c_1(L,h^L)=-\pr_1^*\omega_{FS}\le0$ on $X$.} For $y\in Y$, the slice $\iota_y:\PP^j\to Z$, $x\mapsto(x,y)$, satisfies $\pr_1\circ\iota_y=\mathrm{id}_{\PP^j}$, so $\iota_y^*\circ\pr_1^*$ is the identity on $H^j(\PP^j,\cO(-k))$ and $\pr_1^*$ is injective on it. Hence, by Lemma~\ref{lem:restr} 
and Serre duality,
\[ \begin{aligned} \dim H^j(X,L^k)\ &\ge\ \dim H^j(Z,L^k)\ \ge\ \dim H^j(\PP^j,\cO(-k))\\ &=\dim H^0(\PP^j,\cO(k-j-1))=\binom{k-1}{j}\sim\frac{k^j}{j!},\quad k\rightarrow +\infty. \end{aligned} \] The degree $j$ lies in the range of Theorem~\ref{thm:A} whenever $q\le n-j-1$. So the order $k^j$ in \eqref{eq:A} cannot be improved in general.
\end{example}

\section{Proof of Theorem~\ref{thm:B}}\label{sec:singular}

\textbf{Proof of Theorem~\ref{thm:B}}: We use the notation of \cite[Sect.~2]{CMW}.
The singular locus $S:=S(h^L)$ is closed in $X$ and $S\subset X_{c_0}$, so it is compact. By \cite[Sect.~2.1]{CMW} it is the zero set of the ideal sheaf $\cI$, hence a nowhere dense analytic subset of $X$. 
{Let $\pi:\Xt\to X$ be the proper modification, given by a composition of finitely many blow-ups with smooth centres \cite[Theorem~2.4]{CMW}. It is biholomorphic over $X\setminus S$.
	Then $\Xt$ is $q$-concave with the exhaustion function $\tilde\varrho=\varrho\circ\pi$ and the exceptional set $\widetilde K:=\pi^{-1}(K\cup S)\subset\pi^{-1}(X_{c_0})=\Xt_{c_0}$.
	
	 The set $\pi^{-1}(S)$ is the support of a divisor $\sum_ic_i\widetilde D_i$ with normal crossings and $c_i\in\N_{>0}$. For $\Lt:=\pi^*L$ with the metric $h^{\Lt}:=\pi^*h^L$ we have \cite[(2.3)]{CMW}
\[ \sI(h^{\Lt^k})=\cO_{\Xt}\Big(-\sum_i\lfloor kcc_i\rfloor\widetilde D_i\Big),\qquad k\ge1. \]
Write $c=\nu/m$ with $\nu,m\in\N_+$, and let $\Lh:=\Lt^m\otimes\cO_{\Xt}(-\nu\sum_ic_i\widetilde D_i)$ with the smooth Hermitian metric $h^{\Lh}$ of \cite[Theorem~2.4(B)]{CMW}.
By \cite[(2.5)]{CMW}, on $\Xt_{c_0}\setminus\pi^{-1}(S)$ we have
\[ c_1(\Lh,h^{\Lh})=m\,c_1(\Lt,h^{\Lt})=m\,\pi^*c_1(L,h^L)\le0 . \]
Since $h^{\Lh}$ is smooth and $\pi^{-1}(S)$ is nowhere dense, it follows that $c_1(\Lh,h^{\Lh})\le0$ on $\Xt_{c_0}$.

For $0\le m'<m$, let $F_{m'}$ be the line bundle \cite[(3.6)]{CMW} on $\Xt$, with any smooth Hermitian metric. By 
Theorem~\ref{thm:A} for $\Xt$, $\tilde\varrho$, $\widetilde K$, $c_0$, $(\Lh,h^{\Lh})$ and $F_{m'}$, there exists $C'>0$ such that
\[ \dim H^j\big(\Xt,\Lh^{k'}\otimes F_{m'}\big)\le C'k'^{\,j},\qquad 0\le j\le n-q-1,\ k'\ge1,\ 0\le m'<m.\]} By \cite[Theorem~2.4(C), (3.5)--(3.7)]{CMW}, we have 
for $k=mk'+m'$ sufficiently large,
\[ \dim H^j\big(X,L^k\otimes E\otimes\sI(h^{L^k})\big)= \dim H^j\big(\Xt,\Lh^{k'}\otimes F_{m'}\big)\leq C' k^j. \]
For small $k\geq 1$, 
it follows from Andreotti-Grauert's finiteness theorem \cite{AG}.\qed

{\it Acknowledgments.}
The author was supported by Natural Science Foundation of Henan Province of China (No.~252300420324), Science and Technology Tackling Project of Henan Province (No.~262102520039), High-level Talent Research Start-up Project Funding of Henan Academy of Sciences (No.~241819110), the Scientific and Technological Research Project of Henan Academy of Sciences (No.~20262319005, No.~20262619001). The construction of the complete metric was discovered during discussion with the AI (Claude).

\end{document}